\documentclass[11pt]{article}

\usepackage{geometry}
\usepackage{amsthm, amsmath, amsfonts, amssymb, mathtools, mathrsfs}
\usepackage{url, hyperref}
\usepackage{xcolor}
\definecolor{lightbrown}{HTML}{C8A27A}
\usepackage{graphicx}

\newtheorem{theorem}{Theorem}[section]
\newtheorem*{theorem*}{Theorem}

\theoremstyle{remark}

\makeatletter
\newcommand{\subjclass}[2][2020]{%
	\let\@oldtitle\@title%
	\gdef\@title{\@oldtitle\footnotetext{#1 \emph{Mathematics subject classification}: #2}}%
}
\newcommand{\keywords}[1]{%
	\let\@@oldtitle\@title%
	\gdef\@title{\@@oldtitle\footnotetext{\emph{Key words and phrases}: #1}}%
}
\makeatother
\renewcommand{\ge}{\geqslant}
\renewcommand{\le}{\leqslant}

\newcommand{\bbZ}{\mathbb{Z}}
\newcommand{\bbQ}{\mathbb{Q}}
\newcommand{\bbR}{\mathbb{R}}

\DeclareMathOperator{\num}{num}

\numberwithin{equation}{section}

\allowdisplaybreaks

\title{An elementary lower bound for the counting function of irregular primes}
\author{Li Lai}
\date{}


\begin{document}
\maketitle

\begin{abstract}
Let $I(x)$ denote the number of irregular primes not exceeding $x$.
GPT-6.3 Astra proves that
\[
I(x) \geqslant (1-o(1)) \frac{\log x \cdot \log\log\log x}{(\log\log x)^2} \quad\text{as~} x \to \infty,
\]
which improves on a 2015 result of Luca, Pizarro-Madariaga, and Pomerance.
Starting from Kummer's criterion for irregularity, GPT-6.3 Astra's two-page proof uses only the Euler product for the Riemann zeta function, Euler's formula for even zeta values, the von Staudt--Clausen theorem, Chebyshev's estimates, and an elementary double-counting argument.
\end{abstract}

\section*{AI disclosure}

The proof was generated by GPT-6.3 Astra.
The author did not contribute to the mathematical ideas underlying the proof. 
His contribution was limited to revising the presentation of the proof and writing the introduction.

\section{Introduction}

An odd prime $p$ is called \emph{regular} if the class number of the field $\bbQ(e^{2\pi\sqrt{-1}/p})$ is coprime to $p$; otherwise, $p$ is called \emph{irregular}.
By Kummer's criterion (see \cite[Theorem~5.34]{Was1997}), an odd prime $p$ is irregular if and only if $p$ divides $\num(B_{2j})$ for some integer $j$ with $1 \le j \le (p-3)/2$, where the Bernoulli numbers $B_{j}$ are defined by the generating function
\[
\frac{t}{e^t-1} = \sum_{j=0}^{\infty} \frac{B_j}{j!}t^{j},
\]
and $\num(B_{2j})$ denotes the numerator of $B_{2j}$ when written in lowest terms.
The first few irregular primes are
\[
37,\ 59,\ 67,\ 101,\ 103,\ 131,\ 149,\ 157,\ 233,\ 257,\ 263,\ 271,\ 283,\ 293,\ 307,\ldots.
\]

The study of regular and irregular primes originated in Kummer's work on Fermat's Last Theorem.
Kummer proved that, for every regular prime $p$, the Fermat equation $X^p+Y^p=Z^p$ has no integer solutions with $XYZ \ne 0$ (see \cite[Theorems~1.1 and~9.3]{Was1997}).
Wiles \cite{Wil1995}, relying in part on joint work with Taylor \cite{TW1995}, proved Fermat's Last Theorem in full by establishing the modularity of semistable elliptic curves over $\bbQ$.
More recently, OpenAI \cite{OAI2026+} used height inequalities from arithmetic tensor geometry to prove Beal's conjecture, which asserts that if $X^a+Y^b=Z^c$ in positive integers with $a,b,c\ge 3$, then $X,Y,Z$ have a common prime divisor.

Nevertheless, the distribution of regular and irregular primes
remains of interest in its own right.
For $x>0$, let $\pi(x)$ be the prime-counting function and let
\[
I(x) \coloneq \#\left\{ \text{irregular primes~} p \le x \right\}
\]
be the counting function of irregular primes.
In 1964, Siegel \cite{Sie1964} used a probabilistic heuristic to conjecture that
\[
I(x) \overset{?}{\sim} \left(1 -e^{-1/2}\right)\pi(x) \sim \left(1 -e^{-1/2}\right) \frac{x}{\log x} \quad \text{as~} x \to \infty.
\]
In other words, the conjectured proportion of irregular primes is $1-e^{-1/2} \approx 39.3469\%$.
The computations of Hart, Harvey, and Ong
\cite[Table~2]{HHO2017} give
\[
\frac{I(2^{31})}{\pi(2^{31})} = \frac{41346444}{105097565} \approx 39.3410\%,
\]
in close agreement with Siegel's prediction.

In 1915, Jensen \cite{Jen1915} proved that $I(x) \to \infty$.
Indeed, he showed that there are infinitely many irregular primes congruent to $3 \pmod{4}$.
In 1954, Carlitz \cite{Car1954} gave a simple new proof of $I(x) \to \infty$.
Montgomery \cite{Mon1965} and Mets\"ankyl\"a \cite{Met1971} subsequently obtained further results on the distribution of irregular primes in residue classes.
On the other hand, it remains open whether there are infinitely many regular primes. 
Recently, building on the work of Matsusaka \cite{Mat2026+}, Bachmann \cite{Bac2026+} gave an AI-assisted proof that $p \nmid \num(B_{p-3})$ for infinitely many primes $p$.
For other partial results in this direction, see \cite{CCE2026+,GT2026+}.

To the best of the author's knowledge, the first nontrivial quantitative lower bound for $I(x)$ was published in 2015 by Luca, Pizarro-Madariaga, and Pomerance \cite{LPP2015}. 
They proved that, as $x\to\infty$,
\[
I(x) \ge (1-o(1)) \frac{\log\log x}{\log\log\log x}.
\]
Their proof made use of sieve methods, Siegel's lemma, and Baker's theory of linear forms in logarithms of algebraic numbers.
%In \cite[\S 7]{LPP2015}, they also gave a conditional argument for the stronger lower bound
%\[
%I(x) \gg \frac{\log x}{(\log\log x)^2}.
%\]

In this note, we present the following result obtained by GPT-6.3 Astra: 

\begin{theorem}\label{main}
As $x \to \infty$, 
\[
I(x) \geqslant (1-o(1)) \frac{\log x \cdot \log\log\log x}{(\log\log x)^2}.
\]
\end{theorem}
This improves on the aforementioned result of Luca, Pizarro-Madariaga, and Pomerance \cite{LPP2015}.
The proof uses only the Euler product for the Riemann zeta function, Euler's formula for even zeta values, the von Staudt--Clausen theorem, Chebyshev's estimates (see \cite[Corollary~1.10, Corollary~B.3, Exercises~B.28--B.32, and Corollary~2.6]{MV2007}, respectively), and an elementary double-counting argument.

We briefly outline GPT-6.3 Astra's proof.
The starting point is the products of even zeta values, which is related to some ideas of Luca and Pizarro-Madariaga \cite{LP2012}.
The Euler product for the Riemann zeta function implies that the identity
\[
\log\left( \prod_{j=1}^n\zeta(2j)^{c_j} \right)
=\sum_{p\text{ prime}} \sum_{a=1}^{\infty} \frac{F(p^{-2a})}{a}
\]
is valid for every polynomial $F(t) = \sum_{j=1}^n c_j t^j \in \bbZ[t]$.
GPT-6.3 Astra's key observation is that one can construct a large family of polynomials such that, for any two distinct members $F$ and $\widetilde{F}$, the difference $F(p^{-2a})-\widetilde{F}(p^{-2a})$ vanishes for all sufficiently small prime powers $p^a$ and has a fixed sign for all remaining prime powers.
Consequently, the corresponding products of even zeta values are pairwise distinct.
On the other hand, Euler's formula for even zeta values allows us to bound the number of such even zeta products in terms of $I(x)$.
Comparing the two estimates yields Theorem~\ref{main}.

\section{Proof of Theorem~\ref{main}}

Let $x$ be sufficiently large and put
\begin{equation*}
y = \left\lfloor \frac{\log x}{2\log\log x} \right\rfloor \quad\text{and}\quad z = \left\lfloor \frac{\log y}{(\log\log y)^2} \right\rfloor.
\end{equation*}
Let $t$ be an indeterminate.
For any polynomial $F(t) = \sum_{j=1}^{y} c_j t^j \in \bbZ[t]$, define
\begin{equation*}
Z(F) \coloneq \prod_{j=1}^{y} \zeta(2j)^{c_j} \in \bbR,
\end{equation*}
where $\zeta(\cdot)$ is the Riemann zeta function.
Let $N$ be the number of distinct values of $Z(F)$ when $F$ ranges over the following family of polynomials:
\begin{equation}\label{list}
F(t) = F_0(t) \sum_{j=1}^{y-z} a_j t^j, \quad\text{where~} F_0(t) = \prod_{k=1}^{z}\left( 1 - k^2 t \right), \quad a_1,a_2,\ldots,a_{y-z} \in \{0,1,\ldots,z^2-1\}.
\end{equation}
We will prove Theorem~\ref{main} by estimating $N$ in two ways. 

First, we show that the map $F\mapsto Z(F)$ is injective on the family \eqref{list}. It follows that
\begin{equation}\label{N1}
N = z^{2(y-z)}, \quad \log N \sim 2y\log\log y.
\end{equation}
Indeed, taking logarithms in the absolutely convergent Euler
product gives $\log \zeta(2j) = \sum_{p^a} p^{-2aj}/a$. 
Therefore,
\begin{equation}\label{logZ}
\log Z(F) = \sum_{p \text{~prime},\ a \ge 1} \frac{F(p^{-2a})}{a} = \sum_{\substack{p^{a} > z \\ p \text{~prime},\ a \ge 1}} \frac{F(p^{-2a})}{a},
\end{equation}
where the last equality follows from the fact that $F(t)$ vanishes at $t = k^{-2}$ for any positive integer $k \le z$.
For any two distinct polynomials $F(t)=F_0(t) \sum_{j=1}^{y-z} a_j t^j$ and $\widetilde{F}(t)=F_0(t) \sum_{j=1}^{y-z} \widetilde{a}_j t^j$ in the family \eqref{list}, let $j_0$ be the smallest index such that $a_{j_0} \neq \widetilde{a}_{j_0}$.
We may assume $a_{j_0} > \widetilde{a}_{j_0}$. 
For any $0 < t < z^{-2}$, we have
\[
\sum_{j=1}^{y-z} a_j t^j - \sum_{j=1}^{y-z} \widetilde{a}_j t^j > t^{j_0} - (z^2-1) \sum_{j=j_0+1}^{\infty} t^j = t^{j_0}\left( 1 - \frac{(z^2-1)t}{1-t} \right) > 0
\]
and $F_0(t) > 0$.
Thus, $F(p^{-2a}) > \widetilde{F}(p^{-2a})$ for any prime power $p^a>z$, and hence \eqref{logZ} implies $\log Z(F) > \log Z(\widetilde{F})$.
This completes the proof of \eqref{N1}.

Now, for $1 \le j \le y$, Euler's formula for even zeta values and the von Staudt--Clausen theorem imply that
\begin{equation}\label{2.6}
\frac{\zeta(2j)}{(2\pi)^{2j}} = \frac{|B_{2j}|}{2(2j)!} = \frac{A_j}{Q}, \quad\text{where~} Q=2(2y)!\prod_{\substack{p \le 2y+1 \\ p \text{~prime}}} p, \quad A_j \in \bbZ, \quad 0 < A_j < Q.
\end{equation}
Here, $0 < A_j < Q$ follows from $0 < \zeta(2j)/(2\pi)^{2j} \le \zeta(2)/(2\pi)^2 < 1$.
By Chebyshev's estimates, we have $\log Q \le 2y\log(2y) + O(y) \le \log x$ for sufficiently large $x$, since $\log(2y) \le \log\log x - \log\log\log x$.
If a prime $p>2y+1$ divides $A_j$, then $p\mid\num(B_{2j})$.
Since $2j\le 2y\le p-3$, Kummer's criterion implies that $p$ is irregular. Moreover, $p \le A_j < Q \le x$.
Let $S$ be the set
\[
S \coloneq \left\{ 2\pi \right\} \cup \left\{ \text{all primes~} p \le 2y+1  \right\} \cup \left\{ \text{all irregular primes~} p \le x \right\}.
\]
It follows from \eqref{2.6} that, for $1\le j\le y$,
\[
\zeta(2j) = \prod_{s \in S} s^{e_{j,s}}, \quad\text{where~} e_{j,2\pi}=2j \text{~and~} e_{j,p} = v_p(A_j) -v_p(Q) \text{~for any prime~} p \in S.
\]

Let 
\[
E_s \coloneq \sum_{j=1}^{y} |e_{j,s}|, \quad s \in S.
\]
Since $A_j < Q \le x$, we have 
\begin{equation}\label{2.7}
\sum_{s \in S} E_s = \sum_{j=1}^{y} \sum_{s \in S} |e_{j,s}| \le \sum_{j=1}^{y} \left( 2j + \frac{\log A_j}{\log 2} + \frac{\log Q}{\log 2} \right) \ll y^2+y\log x \ll y^2 \log y.
\end{equation}
Since the sum of the absolute values of the coefficients of $F_0$
is $F_0(-1)$, the coefficients of every polynomial
$F(t) = \sum_{j=1}^{y} c_jt^j$ in the family \eqref{list} satisfy
\begin{equation}\label{2.8}
|c_j| \le H \coloneq z^2 \prod_{k=1}^{z}\left(1+k^2\right) = \exp\big( O( z\log z ) \big) = y^{o(1)}.
\end{equation}
Therefore, 
\[
Z(F) = \prod_{j=1}^{y} \zeta(2j)^{c_j} = \prod_{s \in S} s^{e_{F,s}}, \quad\text{where~} e_{F,s} = \sum_{j=1}^{y} c_j e_{j,s} \in \bbZ.
\]
By \eqref{2.8} and the definition of $E_s$, we have $|e_{F,s}| \le H E_s$. 
Counting the possible exponent vectors $(e_{F,s})_{s\in S}$, we obtain $N \le \prod_{s \in S}\left( 1+ 2HE_s \right)$. 
By the definition of the set $S$ and Chebyshev's estimates,
\begin{equation}\label{2.9}
\frac{y}{\log y} \ll |S| \le I(x) + O\left( \frac{y}{\log y} \right).	
\end{equation}
Thus, the AM--GM inequality, \eqref{2.7}, \eqref{2.8}, and the first inequality in \eqref{2.9} yield
\begin{equation}\label{N2}
N \le \prod_{s \in S}\left( 1+2HE_s\right) \le \left( 1 + \frac{2H}{|S|} \sum_{s \in S} E_s \right)^{|S|} \le y^{(1+o(1))|S|}.
\end{equation}
Here the last inequality follows from $\frac{2H}{|S|}\sum_{s\in S}E_s \ll Hy(\log y)^2=y^{1+o(1)}$.
Comparing \eqref{N1} with \eqref{N2}, we obtain $|S| \ge (2-o(1)) y \log\log y / \log y$.
Therefore, by the second inequality in \eqref{2.9}, 
\[
I(x) \ge |S|-O\left(\frac{y}{\log y}\right) \ge (2-o(1)) \frac{y \log\log y}{\log y} = (1-o(1)) \frac{\log x \cdot \log\log\log x}{(\log\log x)^2},
\]
completing the proof of Theorem~\ref{main}.

\vspace*{3mm}
\begin{flushright}
\begin{minipage}{158mm}\sc\footnotesize
School of Mathematical Sciences, Xiamen University, Fujian, China \\
{\it E-mail address}:  \href{mailto:lilai@xmu.edu.cn}{{\tt lilai@xmu.edu.cn}} 
\vspace*{3mm}
\end{minipage}
\end{flushright}

\end{document}